\documentclass[12pt]{article}

\usepackage[a4paper,margin=1in]{geometry}
\usepackage{amsmath,amssymb,amsthm}
\usepackage{enumitem}
\usepackage{hyperref}
\usepackage{booktabs}

\newtheorem{theorem}{Theorem}[section]
\newtheorem{lemma}{Lemma}[section]
\newtheorem{corollary}{Corollary}[section]

\newtheorem{remark}{Remark}[section]
\newtheorem{example}{Example}[section]

\newcommand{\M}{M_n(\mathbb C)}
\DeclareMathOperator{\tr}{tr}

\title{A Quantitative Refinement of the Seiler--Simon Determinant Inequality}

\date{}

\author
{
Mohammad Alakhrass \\
{\small\texttt{malakhrass@sharjah.ac.ae}}%
}

\begin{document}

\maketitle

\begin{abstract}
We prove a quantitative refinement of the Seiler--Simon determinant
inequality. For complex $n\times n$ matrices $A_1,\ldots,A_m$, set
\[
X=\sum_{k=1}^m A_k,\qquad
L=\sum_{k=1}^m |A_k^*|,\qquad
R=\sum_{k=1}^m |A_k|,
\]
where $|A|=(A^*A)^{1/2}$. Let
\[
\eta=\frac{\sum_{k=1}^m\|A_k\|_1-\|X\|_1}
{(1+\|L\|)(1+\|R\|)},
\]
where $\|\cdot\|_1$ denotes the trace norm and $\|\cdot\|$ the
operator norm. With $G=\sqrt{\det(I+L)\det(I+R)}$, we prove the sharp
exponential bound
\[
\det(I+|X|)\leq Ge^{-\eta}.
\]
The largest constant $c$ for which the bound with $Ge^{-c\eta}$
holds for every finite family of matrices is $1$.
We also show that $0\leq 2\eta<n$ and obtain the
dimension-dependent refinement
\[
\det(I+|X|)\leq G\left(1-\frac{2\eta}{n}\right)^{n/2},
\]
which gives a strictly smaller upper bound than $Ge^{-\eta}$
whenever $\eta>0$. Equality in the two-modulus bound
$\det(I+|X|)\leq G$ holds exactly when the summands share a common
unitary polar factor. Numerical examples illustrate the improvement
over the classical product bound and compare the exponential and
dimension-dependent estimates.
\end{abstract}



\section{Introduction}

Let $\M$ denote the algebra of all $n\times n$ complex matrices.
For $A\in\M$, let $|A|=(A^*A)^{1/2}$. The scalar triangle
inequality gives
\[
1+|a+b|\leq 1+|a|+|b|\leq (1+|a|)(1+|b|).
\]
The matrix-order inequality $|A+B|\leq |A|+|B|$ can fail.
Nevertheless, the theorem of Seiler and Simon~\cite{SeilerSimon1975}
gives, in finite dimensions,
\[
\det(I+|A+B|)\leq\det(I+|A|)\det(I+|B|).
\]
Here $\det(I+|A|)=\prod_{j=1}^n(1+s_j(A))$, where $s_j(A)$ denotes
the $j$th singular value of $A$. Iterating gives the bound for any finite sum.

Thompson~\cite{Thompson1976} proved that for arbitrary matrices
$A,B\in\M$, there exist unitary matrices $U$ and $V$ such that
\[
I+|A+B|
\leq U(I+|A|)^{1/2}V(I+|B|)V^*(I+|A|)^{1/2}U^*.
\]
The determinant is monotone on positive definite matrices in this
order. On taking the determinant of the right-hand side, the unitary
factors cancel and the two square-root factors contribute
$\det(I+|A|)$, giving the Seiler--Simon bound.

Rotfel'd's trace inequality provides a related viewpoint
\cite{ThompsonSingular1976}. For a nondecreasing concave
function $f:[0,\infty)\to\mathbb R$ with $f(0)=0$, it gives
\[
\tr f(|A+B|)\leq\tr f(|A|)+\tr f(|B|).
\]
The choice $f(t)=t$ gives the trace-norm triangle inequality.
The choice $f(t)=\log(1+t)$ gives the logarithmic form of the
Seiler--Simon inequality, since
$\tr\log(I+C)=\log\det(I+C)$ for $C\geq0$.

Throughout, let $A_1,\ldots,A_m\in \M$ and write
\[
X=\sum_{k=1}^m A_k,\qquad
L=\sum_{k=1}^m|A_k^*|,\qquad
R=\sum_{k=1}^m|A_k|.
\]
\[
G= \sqrt{\det(I+L)\det(I+R)} \qquad P=\prod_{k=1}^m\det(I+|A_k|).
\]

Our starting point is the comparison
\[
\det(I+|X|)\leq G\leq P.
\]
A standard positive semidefinite block argument gives the first
inequality. We sum the positive semidefinite blocks obtained from the polar
decompositions of the $A_k$, add a positive semidefinite block
constructed from a unitary polar factor of $X$, and take a Schur
complement. The proof of Theorem~2.2 in
\cite{SababhehCondeMoradi2023} also uses block summation in the
study of Lieb functions, which were introduced in \cite{Lieb1976}.
Positive semidefinite block techniques also appear in determinant
inequalities for sectorial matrices
\cite{AlakhrassSababheh2020,Alakhrass2021}. The second inequality,
$G\leq P$, follows by applying the determinant bound for sums of
positive semidefinite matrices separately to $L$ and $R$.

Our main result gives a sharp trace-norm correction to the first
inequality in the chain, $\det(I+|X|)\leq G$. In logarithmic form,
the starting bound is
\[
\log\!\left(\frac{G}{\det(I+|X|)}\right)\geq 0.
\]
We quantify this logarithmic gap in terms of the trace-norm deficit
\[
\Delta=\sum_{k=1}^m\|A_k\|_1-\|X\|_1
      =\tr R-\tr|X|,
\]
where $\|\cdot\|_1$ denotes the trace norm. Specifically, we prove that
\[
\log\!\left(\frac{G}{\det(I+|X|)}\right)
\geq \frac{\Delta}{(1+\|L\|)(1+\|R\|)}
\geq 0,
\]
where $\|\cdot\|$ denotes the operator norm.

We express the logarithmic gap in terms of a Schur complement
and bound the complement from below by a positive multiple of
a positive semidefinite matrix with trace $2\Delta$. The resulting
estimate strictly improves the two-modulus bound whenever
$\Delta>0$. Corollary~\ref{cor:jensen-refinement} gives a further
dimension-dependent improvement. Equality in the two-modulus bound holds if and only
if all the summands share a common unitary polar factor.
Taking $A_1=sI$ and $A_2=-sI$ and letting $s\downarrow0$ shows
that the coefficient $1$ in the logarithmic lower bound is optimal.

\section{The Two-Modulus Determinant Bound}

\subsection{Preliminaries}

We write $X\geq 0$ and $X>0$ to mean that $X$ is positive
semidefinite and positive definite, respectively. For Hermitian
matrices $X$ and $Y$ of the same size, we write $X\leq Y$ if
$Y-X\geq 0$.

We recall three standard facts about positive semidefinite block
matrices and include short proofs for completeness.

\begin{lemma}[Schur complement criterion]\label{lem:schur-complement}
Let $A>0$ and $B>0$, and let $X$ be a matrix of compatible size.
Define the Schur complement of $B$ by
\[
T=A-XB^{-1}X^*,
\]
and set $K=A^{-1/2}XB^{-1/2}$. Then
\[
\begin{pmatrix}
A & X\\
X^* & B
\end{pmatrix}\geq 0
\quad\Longleftrightarrow\quad
T\geq 0
\quad\Longleftrightarrow\quad
\|K\|\leq 1.
\]
\end{lemma}

\begin{proof}
With $S=\begin{pmatrix}I&XB^{-1}\\0&I\end{pmatrix}$, we have
\[
\begin{pmatrix}A&X\\X^*&B\end{pmatrix}
=S\begin{pmatrix}T&0\\0&B\end{pmatrix}S^*.
\]
Since $S$ is invertible and $B>0$, the block matrix is positive
semidefinite exactly when $T\geq0$. Moreover,
$A^{-1/2}TA^{-1/2}=I-KK^*$, so $T\geq0$ is equivalent
to $\|K\|\leq1$.
\end{proof}

\begin{lemma}[Determinant inequality for positive block matrices]\label{L1}
Let $A$, $B$, and $X$ be complex $n\times n$ matrices. If
\[
\begin{pmatrix}
A & X\\
X^* & B
\end{pmatrix}\geq 0,
\]
then
\[
|\det X|^2\leq \det A\,\det B.
\]
\end{lemma}

\begin{proof}
If $A,B>0$, Lemma~\ref{lem:schur-complement} gives
$\|A^{-1/2}XB^{-1/2}\|\leq1$. Thus the determinant of
$K=A^{-1/2}XB^{-1/2}$ has modulus at most $1$, since all its
singular values are at most $1$. Taking determinants in
$X=A^{1/2}KB^{1/2}$ gives the claim. If either diagonal block is
singular, apply the result with $A+\varepsilon I$ and
$B+\varepsilon I$ and let $\varepsilon\downarrow0$.
\end{proof}

\begin{lemma}[Positive block from the polar decomposition]\label{L2}
For every $A\in\M$,
\[
\begin{pmatrix}
|A^*| & A\\
A^* & |A|
\end{pmatrix}\geq 0.
\]
\end{lemma}

\begin{proof}
Write $A=U|A|$, where $U$ is unitary. If $A$ is singular, such a
$U$ is obtained by extending the partial isometry in the polar
decomposition to a unitary matrix.
Then $|A^*|=U|A|U^*$. With
\[
C=\begin{pmatrix}
U\\
I
\end{pmatrix}|A|^{1/2},
\]
we obtain
\[
\begin{pmatrix}
|A^*| & A\\
A^* & |A|
\end{pmatrix}
=CC^*\geq 0.
\]
\end{proof}
\subsection{The determinant bounds}
\begin{theorem}[Classical and two-modulus bounds]
\label{prop:classic}
One has
\[
\det(I+|X|)\leq G\leq P.
\]
In particular, when $m=2$, this yields the classical Seiler--Simon
inequality
\[
\det(I+|A_1+A_2|)
\leq \det(I+|A_1|)\det(I+|A_2|).
\]
\end{theorem}

\begin{proof}
By Lemma~\ref{L2}, for each $k=1,\ldots,m$,
\[
\begin{pmatrix}
|A_k^*| & A_k\\
A_k^*   & |A_k|
\end{pmatrix}\geq 0.
\]
Summing these inequalities gives
\[
\begin{pmatrix}
L   & X\\
X^* & R
\end{pmatrix}\geq 0.
\]
Choose a unitary matrix $W$ such that $X=W|X|$. 
Adding the positive semidefinite matrix
\[
\begin{pmatrix}W\\ I\end{pmatrix}
\begin{pmatrix}W^*&I\end{pmatrix}
=
\begin{pmatrix}
I   & W\\
W^* & I
\end{pmatrix}
\]
gives
\[
\begin{pmatrix}
I+L     & X+W\\
X^*+W^* & I+R
\end{pmatrix}\geq 0.
\]
It follows from Lemma~\ref{L1} that
\[
|\det(X+W)|^2\leq \det(I+L)\det(I+R).
\]
Since $X+W=W(I+|X|)$ and $|\det W|=1$, taking square roots yields
\[
\det(I+|X|)
\leq \bigl(\det(I+L)\det(I+R)\bigr)^{1/2}
=G.
\]

To prove $G\leq P$, let $C,D\geq 0$. Factoring out $I+C$ and
using $\det(I+UV)=\det(I+VU)$, we obtain
\begin{align*}
\det(I+C+D)
&=\det(I+C)\det\bigl(I+(I+C)^{-1}D\bigr)\\
&=\det(I+C)
  \det\bigl(I+D^{1/2}(I+C)^{-1}D^{1/2}\bigr).
\end{align*}
Because $0<(I+C)^{-1}\leq I$, we have
\[
0\leq D^{1/2}(I+C)^{-1}D^{1/2}\leq D.
\]
If $0<Q\leq Z$, all eigenvalues of $Q^{-1/2}ZQ^{-1/2}$ are at
least $1$. Taking determinants gives $\det Q\leq\det Z$.
Applying this monotonicity here yields
\[
\det(I+C+D)\leq \det(I+C)\det(I+D).
\]

Applying this inequality successively to the summands of $L$ and $R$
gives
\[
\det(I+L)\leq\prod_{k=1}^m\det(I+|A_k^*|),
\qquad
\det(I+R)\leq\prod_{k=1}^m\det(I+|A_k|)=P.
\]
For each $k$, the eigenvalues of $|A_k|$ and $|A_k^*|$ are the
singular values of $A_k$, counted with multiplicity. Hence the
first product also equals $P$, and
\[
G=\bigl(\det(I+L)\det(I+R)\bigr)^{1/2}\leq P.
\]
\end{proof}

\section{The Quantitative Seiler--Simon Refinement}

Before proving Theorem~\ref{thm:quantitative-seiler-simon}, we establish the following two lemmas used in its proof.

\begin{lemma}\label{L3}
Let $A,B\in\M$ be Hermitian and let
$X\in\M$. If
\[
\begin{pmatrix}
A & X\\
X^* & B
\end{pmatrix}\geq 0,
\]
then
\[
-(A+B)\leq X+X^*\leq A+B.
\]
\end{lemma}

\begin{proof}
For every $v\in\mathbb{C}^n$ and each choice of sign, the positivity
of the block matrix gives
\[
0\leq
\begin{pmatrix}v\\ \pm v\end{pmatrix}^{*}
\begin{pmatrix}
A & X\\
X^* & B
\end{pmatrix}
\begin{pmatrix}v\\ \pm v\end{pmatrix}
=
v^*\bigl(A+B\pm(X+X^*)\bigr)v.
\]
Since this holds for every $v$, both $A+B-(X+X^*)$ and
$A+B+(X+X^*)$ are positive semidefinite. This proves the two
inequalities.
\end{proof}

\begin{lemma}[Schur complement under a triangular congruence]\label{L4}
Let $A,B,X\in \M$, with $A$ and $B$ Hermitian
and $B$ invertible. Set
\[
M=\begin{pmatrix}A&X\\ X^*&B\end{pmatrix},
\qquad
J=\begin{pmatrix}I&0\\ -I&I\end{pmatrix}.
\]
Then the Schur complements of the lower-right block $B$ in
$M$ and $J^*MJ$ are equal.
\end{lemma}

\begin{proof}
Direct multiplication gives
\[
J^*MJ=
\begin{pmatrix}
A-X-X^*+B & X-B\\
X^*-B & B
\end{pmatrix}.
\]
The Schur complement of $B$ in this matrix is
\[
\begin{aligned}
&A-X-X^*+B-(X-B)B^{-1}(X^*-B)\\
&=A-X-X^*+B-\bigl(XB^{-1}X^*-X-X^*+B\bigr)\\
&=A-XB^{-1}X^*.
\end{aligned}
\]
This is the Schur complement of $B$ in $M$.
\end{proof}

\begin{theorem}[A quantitative Seiler--Simon refinement]
\label{thm:quantitative-seiler-simon}
Let $A_1,\ldots,A_m\in \M$, and set
\[
X=\sum_{k=1}^m A_k,\qquad
L=\sum_{k=1}^m |A_k^*|,\qquad
R=\sum_{k=1}^m |A_k|.
\]
Define the trace-norm deficit $\Delta$ and its normalized value $\eta$ by
\[
\Delta=\tr R-\tr|X|,\qquad
\eta=\frac{\Delta}{(1+\|L\|)(1+\|R\|)},
\]
where $\|\cdot\|$ denotes the operator norm. Then $\Delta\geq 0$ and
\[
\det(I+|X|)
\leq
\bigl[\det(I+L)\det(I+R)\bigr]^{1/2}e^{-\eta}.
\]
The inequality is strict when $\Delta>0$.
\end{theorem}

\begin{proof}
If $R=0$, then $\sum_{k=1}^m |A_k|=0$. Since each $|A_k|$ is
positive semidefinite, every $A_k$ is zero and the asserted
inequality holds with equality. Henceforth assume $R\ne 0$.

Choose a unitary polar factor $W$ of $X$, so that $X=W|X|$.
Summing the positive semidefinite blocks given by Lemma~\ref{L2}
and taking the congruence with $Q=\operatorname{diag}(W,I)$ gives
\[
M=Q^*
\begin{pmatrix}
L & X\\
X^* & R
\end{pmatrix}
Q
=
\begin{pmatrix}
L_0 & |X|\\
|X| & R
\end{pmatrix}
\geq 0,
\qquad
L_0=W^*LW.
\]
By Lemma~\ref{L3}, the matrix $E=L_0+R-2|X|$ is positive
semidefinite. Unitary similarity gives $\tr L_0=\tr L$, and
$\tr|A_k^*|=\tr|A_k|$ for every $k$ gives $\tr L=\tr R$. Hence
\[
\tr E
=\tr L_0+\tr R-2\tr|X|
=2(\tr R-\tr|X|)
=2\Delta.
\]
In particular, $\Delta\geq0$.

Adding the positive semidefinite block
$\begin{pmatrix}I&I\\ I&I\end{pmatrix}$ to $M$ gives
\[
M_1=
\begin{pmatrix}
D & H\\
H & B
\end{pmatrix}
\geq0,
\qquad
D=I+L_0,\quad B=I+R,\quad H=I+|X|.
\]
By Lemma~\ref{lem:schur-complement}, the Schur complement of $B$
in $M_1$ is positive semidefinite:
\begin{equation}\label{T1}
T=D-HB^{-1}H\geq0.
\end{equation}
Set
\[
J=\begin{pmatrix}
I & 0\\
-I & I
\end{pmatrix}.
\]
Then
\[
M_2=J^*M_1J=
\begin{pmatrix}
E & |X|-R\\
|X|-R & B
\end{pmatrix}
\geq0.
\]
By Lemma~\ref{L4}, the Schur complement of $B$ is the same in
$M_1$ and $M_2$. Thus
\begin{equation}\label{T2}
T=E-(|X|-R)B^{-1}(|X|-R).
\end{equation}

To estimate the term subtracted from $E$ in \eqref{T2}, apply
the same congruence to $M$:
\[
J^*MJ=
\begin{pmatrix}
E & |X|-R\\
|X|-R & R
\end{pmatrix}
\geq0.
\]
Set $\alpha=\|R\|/(1+\|R\|)>0$. Since
\[
\alpha B-R=\frac{\|R\|I-R}{1+\|R\|}\geq0,
\]
increasing the lower-right block from $R$ to $\alpha B$ gives
\[
\begin{pmatrix}
E & |X|-R\\
|X|-R & \alpha B
\end{pmatrix}
\geq0.
\]
Taking the Schur complement of $\alpha B>0$ and multiplying
the resulting inequality by $\alpha$ gives
\begin{equation}\label{T3}
(|X|-R)B^{-1}(|X|-R)\leq\alpha E.
\end{equation}
Combining \eqref{T2} and \eqref{T3} yields
\begin{equation}\label{T4}
T\geq(1-\alpha)E=\frac{E}{1+\|R\|}.
\end{equation}
Taking traces and using $\tr E=2\Delta$, we obtain
\begin{equation}\label{T5}
\tr T\geq\frac{2\Delta}{1+\|R\|}.
\end{equation}

Now set $K=D^{-1/2}TD^{-1/2}$. Since $T\geq0$, we have $K\geq0$.
Moreover, $D-T=HB^{-1}H>0$, so
\begin{equation}\label{KK}
I-K=D^{-1/2}(D-T)D^{-1/2}>0.
\end{equation}
Thus $0\leq K<I$, and the eigenvalues $\lambda_1\geq\cdots\geq\lambda_n$ of $K$
lie in $[0,1)$. For $0\leq x<1$,
\[
-\log(1-x)=\int_0^x\frac{dt}{1-t}\geq x.
\]
Applying this inequality to the eigenvalues of $K$ gives
\begin{equation}\label{log}
-\log\det(I-K)
=\sum_{j=1}^n-\log(1-\lambda_j)
\geq\sum_{j=1}^n\lambda_j
=\tr K.
\end{equation}

Taking determinants in \eqref{KK} and using $D-T=HB^{-1}H$ gives
\[
\det(I-K)
=\frac{\det(D-T)}{\det D}
=\frac{(\det H)^2}{\det D\,\det B}.
\]
Taking logarithms yields
\begin{equation}\label{KKK}
\log\left(\frac{\sqrt{\det D\,\det B}}{\det H}\right)
=-\frac12\log\det(I-K).
\end{equation}

Since $D=I+L_0$ and $\|L_0\|=\|L\|$, we have
$0<D\leq(1+\|L\|)I$. Taking reciprocals of the eigenvalues
gives $D^{-1}\geq(1+\|L\|)^{-1}I$. A congruence by $T^{1/2}$
therefore yields
\begin{equation}\label{KKKK}
T^{1/2}D^{-1}T^{1/2}\geq\frac{T}{1+\|L\|}.
\end{equation}

Taking traces in \eqref{KKKK} and combining the result with
\eqref{KKK}, \eqref{log}, and \eqref{T5} gives
\begin{align*}
\log\left(\frac{\sqrt{\det D\,\det B}}{\det(I+|X|)}\right)
&=-\frac12\log\det(I-K)\\
&\geq\frac12\tr K\\
&=\frac12\tr(D^{-1}T)
 =\frac12\tr(T^{1/2}D^{-1}T^{1/2})\\
&\geq\frac{\tr T}{2(1+\|L\|)}\\
&\geq\frac{\Delta}{(1+\|L\|)(1+\|R\|)}.
\end{align*}
If $\Delta>0$, then $\tr K\geq 2\eta>0$, so at least one eigenvalue
of $K$ is positive. Since $-\log(1-x)>x$ for $0<x<1$, the first
inequality in the preceding chain is strict.

Finally, $\det D=\det(I+L)$ by unitary similarity, and
$\det B=\det(I+R)$. Rearranging the logarithmic bound and
exponentiating gives the asserted determinant inequality.
\end{proof}

\begin{corollary}[A dimension-dependent refinement]
\label{cor:jensen-refinement}
Let $\eta$ be as in Theorem~\ref{thm:quantitative-seiler-simon}.
Then $0\leq 2\eta<n$ and
\[
\det(I+|X|)
\leq G\left(1-\frac{2\eta}{n}\right)^{n/2}
\leq Ge^{-\eta}.
\]
The second inequality is strict whenever $\Delta>0$.
\end{corollary}

\begin{proof}
If $R=0$, then all the summands vanish. Thus $\eta=0$, and both
inequalities hold with equality.

Suppose $R\ne0$. By the proof of
Theorem~\ref{thm:quantitative-seiler-simon}, there exists a matrix $K$
such that
\[
0\leq K<I,\qquad \tr K\geq 2\eta,\qquad
\log\frac{G}{\det(I+|X|)}=-\frac12\log\det(I-K).
\]
Let $\lambda_1,\ldots,\lambda_n$ be the eigenvalues of $K$.
Since $\lambda_j\in[0,1)$ for every $j$, we have
\[
0\leq 2\eta\leq\tr K<n.
\]

The function $f(t)=-\log(1-t)$ is strictly increasing and strictly
convex on $[0,1)$. By Jensen's inequality with equal weights, followed
by the monotonicity of $f$,
\[
\frac1n\sum_{j=1}^n f(\lambda_j)
\geq f\!\left(\frac{\tr K}{n}\right)
\geq f\!\left(\frac{2\eta}{n}\right).
\]
Consequently,
\[
\log\frac{G}{\det(I+|X|)}
=\frac12\sum_{j=1}^n f(\lambda_j)
\geq -\frac n2\log\!\left(1-\frac{2\eta}{n}\right).
\]
Rearranging and exponentiating yields the first inequality.
For $R\ne0$, equality in this inequality holds exactly when
$K=(2\eta/n)I$. Indeed, strict convexity forces the eigenvalues of $K$
to be equal, and strict monotonicity forces $\tr K=2\eta$. Conversely,
these two conditions give equality in both steps.

For the second inequality, apply $1-t\leq e^{-t}$ with
$t=2\eta/n$ and raise both sides to the power $n/2$. Since
$1-t<e^{-t}$ for $t>0$, the second inequality is strict whenever
$\eta>0$.
\end{proof}

\begin{theorem}[Equality in the two-modulus bound]
\label{cor:equality-sharpness}
Let $A_1,\ldots,A_m\in\M$ and set
\[
X=\sum_{k=1}^m A_k,\qquad
L=\sum_{k=1}^m |A_k^*|,\qquad
R=\sum_{k=1}^m |A_k|.
\]
Write
\[
G=\bigl[\det(I+L)\det(I+R)\bigr]^{1/2},
\qquad
\Delta=\sum_{k=1}^m\|A_k\|_1-\|X\|_1.
\]
Then the following conditions are equivalent:
\begin{enumerate}
\item[\textup{(i)}] $\det(I+|X|)=G$.
\item[\textup{(ii)}] $\Delta=0$.
\item[\textup{(iii)}] There is a unitary matrix $W$ such that
$A_k=W|A_k|$ for every $k=1,\ldots,m$.
\end{enumerate}
\end{theorem}

\begin{proof}
\noindent\textup{(i)} $\Rightarrow$ \textup{(ii)}.
The trace-norm triangle inequality gives $\Delta\geq0$.
By Theorem~\ref{thm:quantitative-seiler-simon},
\[
0\leq \frac{\Delta}{(1+\|L\|)(1+\|R\|)}
\leq \log\frac{G}{\det(I+|X|)}.
\]
If $\det(I+|X|)=G$, the logarithm is zero. Since the
denominator is positive, it follows that $\Delta=0$.

\medskip
\noindent\textup{(ii)} $\Rightarrow$ \textup{(iii)}.
Choose unitary polar factors $W$ of $X$ and $U_k$ of $A_k$.
For each $k$, put $F_k=(W^*U_k-I)|A_k|^{1/2}$. Using
$U_k|A_k|U_k^*=|A_k^*|$ and $W^*X=X^*W=|X|$ gives
\[
\sum_{k=1}^m F_kF_k^*=W^*LW+R-2|X|.
\]
Taking traces and using $\tr(F_kF_k^*)=\|F_k\|_F^2$, where
$\|\cdot\|_F$ denotes the Frobenius norm, gives
$\sum_{k=1}^m\|F_k\|_F^2=2\Delta=0$. Thus $F_k=0$ for
every $k$. Multiplying $F_k=0$ on the right by $|A_k|^{1/2}$
gives $A_k=W|A_k|$, as required.

\medskip
\noindent\textup{(iii)} $\Rightarrow$ \textup{(i)}.
If $A_k=W|A_k|$ for every $k$, then
\[
X=WR,\qquad L=WRW^*.
\]
Since $W$ is unitary and $R\geq0$, we have
$|X|=(R^2)^{1/2}=R$. Also,
$I+L=W(I+R)W^*$, so $\det(I+L)=\det(I+R)$. It follows that
\[
G=\bigl[\det(I+L)\det(I+R)\bigr]^{1/2}
=\det(I+R)=\det(I+|X|).
\]

\end{proof}

\begin{remark}[Optimality of the remainder coefficient]
\label{rem:optimality-remainder}
The coefficient $1$ in Theorem~\ref{thm:quantitative-seiler-simon}
is optimal. More precisely, if
\[
\log\frac{G}{\det(I+|X|)}
\geq c\,\frac{\Delta}{(1+\|L\|)(1+\|R\|)}
\]
holds for every matrix family, then $c\leq 1$.
\end{remark}

\begin{proof}
Take $A_1=sI$ and $A_2=-sI$ with $s>0$. Then $X=0$,
$L=R=2sI$, $G=(1+2s)^n$, and $\Delta=2ns$. A uniform
coefficient $c$ must therefore satisfy
\[
n\log(1+2s)\geq c\,\frac{2ns}{(1+2s)^2}.
\]

Dividing by $2ns/(1+2s)^2$ gives
\[
c\leq (1+2s)^2\frac{\log(1+2s)}{2s}.
\]
Since
\[
\lim_{s\downarrow0}(1+2s)^2\frac{\log(1+2s)}{2s}=1,
\]
we obtain $c\leq1$. Since
Theorem~\ref{thm:quantitative-seiler-simon} establishes the
bound with $c=1$, the coefficient is optimal.
\end{proof}

\begin{example}
Let
\[
A_1=\begin{pmatrix}1&0\\0&0\end{pmatrix},
\qquad
A_2=\begin{pmatrix}0&1\\0&0\end{pmatrix}.
\]
Then $L=\operatorname{diag}(2,0)$, $R=I_2$, and the singular
values of $X=A_1+A_2$ are $\sqrt{2}$ and $0$. Since each summand
has trace norm $1$, we obtain
\[
\Delta=2-\sqrt{2},\qquad
\eta=\frac{2-\sqrt{2}}{6},\qquad
G=2\sqrt{3},\qquad P=4.
\]
For $n=2$, the dimension-dependent bound is $G(1-\eta)$. The exact comparison
is
\[
1+\sqrt{2}
<
2\sqrt{3}(1-\eta)
<
2\sqrt{3}\,e^{-\eta}
<
2\sqrt{3}
<
4.
\]
\end{example}

\begin{example}
Let $A_1=\tfrac12 I_2$ and $A_2=-\tfrac12 I_2$. Then $X=0$,
$L=R=I_2$, and $\Delta=2$. Consequently,
\[
\eta=\frac12,\qquad G=4,\qquad
P=\left(\frac32\right)^4=\frac{81}{16}.
\]
The exact comparison is
\[
1<2<4e^{-1/2}<4<\frac{81}{16}.
\]
\end{example}

Table~\ref{tab:determinant-bounds} compares the actual determinant with
the four upper bounds in both examples. Table~\ref{tab:bound-decreases}
shows how far each upper bound lies above the actual determinant.

\begin{table}[htbp]
\centering
\renewcommand{\arraystretch}{1.12}
\begin{tabular}{@{}lrr@{}}
\toprule
\textbf{Quantity}
    & \multicolumn{1}{c}{\textbf{First example}}
    & \multicolumn{1}{c}{\textbf{Second example}} \\
\midrule
Actual determinant $\det(I+|X|)$      & $2.4142$ & $1.0000$ \\
\addlinespace
Classical product bound $P$           & $4.0000$ & $5.0625$ \\
Baseline bound $G$                    & $3.4641$ & $4.0000$ \\
Exponential bound $Ge^{-\eta}$        & $3.1419$ & $2.4261$ \\
Dimension-dependent bound $G(1-\eta)$ & $3.1259$ & $2.0000$ \\
\bottomrule
\end{tabular}
\caption{Actual determinants and upper bounds, rounded to four decimal places.}
\label{tab:determinant-bounds}
\end{table}

\begin{table}[htbp]
\centering
\renewcommand{\arraystretch}{1.12}
\begin{tabular}{@{}lrr@{}}
\toprule
\textbf{Upper bound}
    & \multicolumn{1}{c}{\textbf{First example}}
    & \multicolumn{1}{c}{\textbf{Second example}} \\
\midrule
Classical product bound $P$           & $1.5858$ & $4.0625$ \\
Baseline bound $G$                    & $1.0499$ & $3.0000$ \\
Exponential bound $Ge^{-\eta}$        & $0.7277$ & $1.4261$ \\
Dimension-dependent bound $G(1-\eta)$ & $0.7117$ & $1.0000$ \\
\bottomrule
\end{tabular}
\caption{Gaps between the upper bounds and the actual determinants.
Each gap is computed by subtracting the actual determinant from the
corresponding upper bound before rounding to four decimal places.}
\label{tab:bound-decreases}
\end{table}

In the first example, the largest decrease between successive upper
bounds occurs when the classical product bound $P$ is replaced by $G$.
In the second example, the largest decrease comes from the trace-norm
correction, which lowers the bound from $4$ to approximately $2.4261$.
The dimension-dependent refinement gives the closest upper bound in
both examples, with gaps of approximately $0.7117$ and exactly $1$,
respectively.

\section*{Statements and Declarations}

\paragraph{Funding.}
The author received no funding for this work.

\paragraph{Competing interests.}
The author declares no competing interests.

\paragraph{Data availability.}
No data sets were generated or analysed during this study.

\paragraph{Use of AI-assisted technologies.}
The author used ChatGPT to assist with language editing, \LaTeX{}
formatting, manuscript organization, consistency checks, and
exploratory computations and numerical checks. The author retained full control over the mathematical
development, analysis, and presentation of the results and takes full
responsibility for the content of the publication.

\end{document}